\documentclass[11pt,a4paper]{article}
\usepackage[left=28mm,right=28mm,top=26mm,bottom=27mm,footskip=13mm]{geometry}
\usepackage[T1]{fontenc}
\usepackage[utf8]{inputenc}
\usepackage{lmodern}
\usepackage{amsmath,amssymb,amsthm,mathpazo}
\usepackage{enumitem,booktabs,xurl,needspace}
\usepackage{microtype}
\usepackage[unicode,hidelinks,bookmarksnumbered]{hyperref}
\hypersetup{pdftitle={Minimax Wasserstein Rates for Gaussian Mixtures with Component-Specific Covariances},pdfauthor={Haocheng Zhang},
 pdfsubject={Statistics Theory. MSC 2020: 62C20, 62F10, 62F12},
 pdfkeywords={Gaussian mixtures, Wasserstein distance, minimax estimation, moment matching, identifiability, adaptation}}
\allowdisplaybreaks[2]
\setlist{nosep,leftmargin=1.8em}
\newtheorem{theorem}{Theorem}
\newtheorem{lemma}[theorem]{Lemma}
\newtheorem{proposition}[theorem]{Proposition}
\newtheorem{corollary}[theorem]{Corollary}
\newcommand{\stage}[1]{\par\addvspace{.52\baselineskip}\noindent\textbf{#1.}\enspace}
\newcommand{\G}{\mathcal G}
\newcommand{\Mcal}{\mathcal M}
\newcommand{\Pcal}{\mathcal P}
\newcommand{\Hcal}{\mathcal H}
\newcommand{\E}{\mathbb E}
\newcommand{\R}{\mathbb R}
\newcommand{\Prob}{\mathbb P}

\newcommand{\TV}{\mathrm{TV}}
\newcommand{\supp}{\operatorname{supp}}
\newcommand{\diam}{\operatorname{diam}}
\newcommand{\tr}{\operatorname{tr}}
\newcommand{\dd}{\,\mathrm d}
\newcommand{\eps}{\varepsilon}
\newcommand{\norm}[1]{\lVert #1\rVert}
\newcommand{\ind}{\mathbf{1}}
\newcommand{\startstep}[1]{\textit{#1.}\enspace}
\newcommand{\arx}[1]{\href{https://arxiv.org/abs/#1}{arXiv:#1}}
\newcommand{\doi}[1]{\href{https://doi.org/#1}{doi:#1}}

\title{\vspace{-1.4em}\LARGE\bfseries Minimax Wasserstein Rates for Gaussian Mixtures\\[3pt]with Component-Specific Covariances}
\author{Haocheng Zhang\\[2pt]
  \small Department of Mathematics, Southern University of Science and Technology\\[-1pt]
  \small\href{mailto:zhanghc2023@mail.sustech.edu.cn}{\texttt{zhanghc2023@mail.sustech.edu.cn}}}
\date{\normalsize December 2026}
\begin{document}
\maketitle

\begin{abstract}
We study the recovery of a finite Gaussian mixing distribution when each
component has its own unknown mean and covariance matrix. For fixed $d$ and $k\ge 2$, we consider
mixtures in $\mathbb{R}^d$ with at most $k$ components. The parameters lie
in a compact set with uniformly positive definite covariances. We impose
no positive lower bound on mixture weights or component separation. For every fixed $1\le p<\infty$,
the minimax expected $W_p$ error is of order $n^{-1/(2\max\{p,q\})}$,
where $q=4k-2$ for the joint mixing distribution and its mean marginal,
and $q=2k-1$ for its covariance marginal. One estimator attains all three
rates. The key is a single coupling that controls both coordinate costs by
differences of observable moments. For the lower bounds we construct two
mixtures matching through order $4k-3$ with all $2k$ means distinct and
all $2k$ variances distinct. We also determine the cost of adaptation to
the number of components and the sharp asymptotics as $p$ grows.
\end{abstract}

\noindent{\small\textbf{Keywords.} Gaussian mixtures, Wasserstein distance,
minimax estimation, moment matching, identifiability, adaptation.\par}
\noindent{\small\textbf{2020 Mathematics Subject Classification.}
Primary 62C20. Secondary 62F10, 62F12.\par}

\section{Introduction}\label{sec:intro}

How accurately can one recover the means of a Gaussian mixture when each
component is free to change its variance? Consider the two distributions
\[
 P_t=\tfrac12 N(-t,1-t^2)+\tfrac12 N(t,1-t^2),
 \qquad P_0=N(0,1),\qquad 0<t<1.
\]
They have the same first three moments. Their fourth moments differ by
$2t^4$, although the means have moved by $t$ and the variances by $t^2$.
Indeed, $\E_{P_t}X^2=1$ and $\E_{P_t}X^4=3-2t^4$.
The reduction in each component variance exactly offsets the variance
introduced by separating the means. A statistician observing only the
mixture must distinguish these two sources of variation.

This difficulty was already present in Pearson's 1894 analysis of
measurements on crabs \cite{Pearson}. Pearson used moment equations to fit
two normal components to an asymmetric frequency curve. The subsequent
identifiability theory of Teicher \cite{Teicher} and Yakowitz and Spragins
\cite{YS} established that the population distribution determines a finite
Gaussian mixture, including in several dimensions. In a sample, however,
the moments are known only approximately. How far can the mixing distribution
move while its observable moments remain within sampling error? Several groups of components may coalesce simultaneously, each at its own rate.

\subsection{Three targets and two critical orders}

Write $G=\sum_j w_j\delta_{(\mu_j,\Sigma_j)}$ for the mixing distribution.
An observation has law $P_G=\sum_j w_j N_d(\mu_j,\Sigma_j)$ and carries no
component label. Besides $G$, we study the two weighted distributions
\[
 M(G)=\sum_j w_j\delta_{\mu_j},\qquad
 C(G)=\sum_j w_j\delta_{\Sigma_j}.
\]
The barycenter of $M(G)$ is $\E_{P_G}X$. Its dispersion measures the
variation of the component means around this vector. Recovering both marginals still leaves a
pairing problem. The two equally weighted laws on
$\{(0,v),(t,v+t^2)\}$ and $\{(0,v+t^2),(t,v)\}$ have the same marginals
but different joint distributions when $t,v>0$.

Wasserstein loss allows a component to split or merge and charges for the
mass actually displaced. Two mechanisms determine the worst-case loss when $k\ge2$.
For a univariate Gaussian density, the identity
$\partial_v\phi_{\mu,v}=\tfrac12\partial_\mu^2\phi_{\mu,v}$ links a change
of variance to a second-order change of location. With at most $k$ components
on each side, cancellations can persist through moment $4k-3$ even when
all component means are distinct. Consequently a location change of order
$t$ and a covariance change of order $t^2$ can remain hard to detect for
$t=n^{-1/(8k-4)}$. The second mechanism already occurs at fixed, well
separated atoms. Transferring weight $\eta$ between two atoms a distance
$D$ apart costs $D\eta^{1/p}$ in $W_p$, and weights differing by order
$n^{-1/2}$ can be statistically indistinguishable.

The slower of these two scales gives the minimax rate. For $k\ge2$ the
transition occurs at $p=4k-2$ for the joint distribution and the mean
marginal, but at $p=2k-1$ for the covariance marginal
(Theorem~\ref{th:rates}). For example, with $k=2$ and $p=4$ the expected
$W_4$ error has order $n^{-1/12}$ for the joint and mean distributions and
$n^{-1/8}$ for the covariance distribution. Collisions still govern the
former two risks, while weight uncertainty already governs the third.
\subsection{Relation to earlier work}\label{sec:prior}

\stage{Known and shared covariances}
For Gaussian location mixtures, Wu and Yang \cite{WY} developed a denoised
method of moments and used moment comparison to control Wasserstein error.
Doss, Wu, Yang and Zhou \cite{Doss} obtained dimension-dependent bounds and
studied unknown isotropic noise. Bui \cite{Bui} considers a general unknown
covariance shared by all components. In the shared-covariance setting,
Schubr \cite[Theorem 2.1 and Lemma 2.2]{Schubr} treats general finite $p$,
with fixed-dimensional location rate $n^{-1/(2\max\{2k,p\})}$.
With a shared covariance, $C(G)$ is a point mass and every coupling
pays the same covariance cost. Allowing each component to have its own
covariance changes both the possible cancellations and the matching
problem. Our results concern fixed dimension and the larger parameter class.

\stage{Component-specific covariances}
Hardt and Price \cite{HP} derived sharp bounds for two Gaussians in a
componentwise formulation. Wu and Yang \cite[Sections 7.1 and 7.3]{WY}
distinguished parameter recovery from mixing-distribution estimation and
gave a $W_1$ lower bound for pure variance mixtures. For overfitted models,
Ho and Nguyen \cite{HN} and Manole and Ho \cite{MH} study local behavior
around a specified truth. Zhang and Zhang \cite{ZZ} and Koide \cite{Koide}
determine the cancellation order in the Ho--Nguyen polynomial system
associated with a single Gaussian. The distinction between such local
results and uniform risk is discussed by Nguyen and Wei
\cite[Section 3.4]{NW} and Zhang and Zhang \cite[p.~7 and Appendix D]{ZZ}.
Here both mixing laws in a comparison may vary with sample size, including
their weights. We seek the worst-case risk over the full class with a given
upper bound on its support size.

\stage{From identifiability to stability}
The zero-count arguments of Kalai, Moitra and Valiant \cite{KMV} and Moitra
and Valiant \cite{MV} lead to finite-moment identifiability. Related rank
results appear in \cite[Corollary 3.5]{Koide} and \cite[Lemma 2.2]{KB}.
Injectivity of the moment map alone gives no sharp modulus of continuity at a
collision. The heat equation creates a dependence among
kernel derivatives that obstructs a direct application of strong
identifiability results such as those considered in \cite{WMN}. Our proof
uses a multiscale decomposition in the spirit of Heinrich and Kahn
\cite{HK}. Anisotropic transport costs appear in Ho and Nguyen
\cite{Sing}, and partial transport has been used to study heterogeneous
rates in \cite{Le}. We bound both coordinate costs under a single plan,
uniformly over all configurations of the two supports.

The converse requires a separate construction. Equal means yield
moment-matching examples for variance mixtures \cite[Proposition 7.1]{GB},
but give no separation in the mean marginal. We prescribe the two support
sizes and arrange for all means and all variances to be distinct
(Theorem~\ref{th:distinct}). The construction uses roots of Hermite polynomials and an
implicit-function argument, tools also used in \cite[Section 4]{KB} for a
different moment-matching problem. It answers the distinct-means question
in \cite[Conjecture 7.2]{GB} in the negative for every $k\ge3$.
The distinction between a worst-case statement and identifiability in
generic position is essential here \cite{LAR,KB3}.

\subsection{Plan of the paper}
Section~\ref{sec:main} states the risk bounds and the underlying transport
inequality. Sections~\ref{sec:rank} and~\ref{sec:transport} prove the
inequality, and Section~\ref{sec:est} constructs the estimator.
Sections~\ref{sec:fibre} and~\ref{sec:lower} establish sharpness.
Section~\ref{sec:adapt} asks what is lost when the number of atoms is unknown.
Section~\ref{sec:large} gives the exact endpoint risk and the asymptotics
for increasing $p$. Section~\ref{sec:discussion} discusses two questions suggested by the results. Appendix~\ref{sec:dualproof} gives a second proof of
the transport bound, and Appendix~\ref{sec:singleton} treats increasing
powers for a single component.

\section{Model and main results}\label{sec:main}
\subsection{Parameter space and loss}
Fix integers $d,k\ge1$, $L>0$ and $0<l<u$. Write
\[
 \Theta=[-L,L]^d\times\{\Sigma=\Sigma^\top:lI\preceq\Sigma\preceq uI\},
 \qquad \G_k=\{G\in\Pcal(\Theta):|\supp G|\le k\}.
\]
Here $\Pcal(\Theta)$ denotes the Borel probability measures on $\Theta$. We observe $n$ independent draws from $P_G=\int N_d(\mu,\Sigma)\dd G(\mu,\Sigma)$.
Weights, means and covariances may all depend on $n$. We count distinct
atoms after merging coincident components, and impose no uniform positive
lower bound on the weights or on the distance between distinct atoms. Let $J(G)=G$ and let $M(G),C(G)$
be the pushforwards to the mean and covariance coordinates, retaining their weights.
The ground distances are
\[
 d_M=\norm{\mu-\mu'}_2,\qquad d_C=\norm{\Sigma-\Sigma'}_F,\qquad d_J=d_M+d_C .
\]
For $T\in\{J,M,C\}$ use $W_p^p=\inf_{\pi}\int d_T^p\dd\pi$, the infimum over
couplings. For $a\in\{1,p\}$ put
\begin{align*}
 \mathcal R_{T,p}^{(a)}(n,k)&=
 \inf_{\widehat T}\sup_{G\in\G_k}\E_{P_G^n} W_p(\widehat T,T(G))^a,\\
 R_{T,p}&=\mathcal R_{T,p}^{(1)},\quad S_{T,p}=\mathcal R_{T,p}^{(p)} .
\end{align*}
The infimum is over all measurable probability-law estimates on the corresponding
compact target space, with the weak Borel structure.
We write $\lesssim$ for an upper bound up to a constant factor and $\asymp$
when both inequalities hold.

\subsection{Minimax rates}

\Needspace{5\baselineskip}
\begin{theorem}[Uniform minimax rates]\label{th:rates}
For $k\ge2$ set $q_J(k)=q_M(k)=4k-2$, $q_C(k)=2k-1$ and $Q=\max\{p,q_T(k)\}$.
For every fixed real $1\le p<\infty$,
\[
 R_{T,p}\asymp n^{-1/(2Q)},\qquad S_{T,p}\asymp n^{-p/(2Q)}.
\]
For $k=1$ the orders are $n^{-1/2}$ and $n^{-p/2}$, respectively. In either case
an estimator in $\G_k$ independent of $p$ attains all the bounds by projection. Constants may depend on $d,k,L,l,u,p$. For finite $p$ the minimax values remain unchanged if we restrict the
parameter space to laws with exactly $k$ atoms, pairwise distinct means
and pairwise distinct covariances.
\end{theorem}

For $k\ge2$ put $r=4k-2$, $s=2k-1$ and $\tau=n^{-1/2}$.
Table~\ref{tab:rates} separates the three regimes. At each boundary
the two mechanisms give the same order without a logarithmic factor.
\begin{table}[htbp]
\centering
\caption{Minimax risk under $W_p^a$ for $k\ge2$ and $a\in\{1,p\}$.}\label{tab:rates}
\begin{tabular}{@{}lccc@{}}
\toprule
Target & $1\le p\le s$ & $s<p<r$ & $p\ge r$\\
\midrule
Joint or mean law & $\tau^{a/r}$ & $\tau^{a/r}$ & $\tau^{a/p}$\\
Covariance law & $\tau^{a/s}$ & $\tau^{a/p}$ & $\tau^{a/p}$\\
\bottomrule
\end{tabular}
\end{table}

If the true order $j$ is known, the theorem applies with $j$ in place of
$k$. Knowing only that the order is strictly less than $k$ gives the class
$\G_{k-1}$ for $k\ge2$. Section~\ref{sec:adapt} considers a single estimator
that must perform well at several unknown orders.

\subsection{Transport bounds from observable moments}
For multi-indices $\alpha$ let $\Mcal_b(G)=(\E_{P_G}X^\alpha)_{|\alpha|\le b}$
and $\Delta_b(G,H)=\norm{\Mcal_b(G)-\Mcal_b(H)}_\infty$. Introduce the auxiliary
metric $\rho=d_M+\sqrt{d_C}$. It satisfies the triangle inequality by subadditivity of the square root. We write $\Pi(G,H)$ for the set of couplings of $G$ and $H$.
\Needspace{5\baselineskip}
\begin{theorem}[A common coupling]\label{th:couple}
If $G\in\G_i$ and $H\in\G_j$, put $b=2(i+j)-2$. There exists a coupling $\pi\in\Pi(G,H)$ such that
\begin{equation}
 \int(d_M^b+d_C^{b/2})\dd\pi\le\int\rho^b\dd\pi
 \le C\Delta_b(G,H). \label{eq:star}
\end{equation}
The constant depends only on $d,i,j,L,l,u$. If $i+j\ge3$, neither cost exponent
on the left can be decreased, even using any larger fixed finite truncation on
the right. For $i+j\ge3$, truncation at $b-1$ fails even for identifying either
marginal. If $i=j=1$, the first moment identifies the mean, and the first two
moments identify the full parameter.
\end{theorem}

\subsection{Proof strategy}
Take $i=j=k$. Projecting the same coupling onto the two coordinates gives
bounds at orders $r$ and $s$, respectively. A bound on $W_1^r$ would not
give the required control of $W_r^r$. For example, if a mass $\eta$ moves
between two points at unit distance, these two quantities are $\eta^r$
and $\eta$.

We first study the signed measure $G-H$ in one dimension. We group atoms
with a common limit, translate and rescale each cluster, and match mass
within it. The main difficulty is to exclude cancellation of the leading
moment coefficients of different clusters. A rank lemma for coalescing
nodes rules this out, allowing us to bound both the transport within
clusters and the redistribution of their residual masses. Finally, we
project onto a direction that preserves all mean and covariance differences
up to fixed factors and lift the resulting plan to the original space.

\section{Linear independence of truncated moment sequences}\label{sec:rank}
For a real pair $(a,v)$ define $E_{a,v}(z)=\exp(az+vz^2/2)$ and
$H_h(a,v)=h![z^h]E_{a,v}$. The second coordinate is a formal variance.
It may be negative in this section and in local coordinates later.

\Needspace{5\baselineskip}
\begin{lemma}[Confluent moment rank]\label{lem:rank}
Let $(a_i,v_i)$ be distinct, let $m_i$ be positive integers and set
$m=\sum_i m_i$. If $\deg P_i\le D_i=2m_i-2$ and
\[
 \sum_i P_i(z)E_{a_i,v_i}(z)=0\pmod {z^{2m-1}},
\]
then all the polynomials are zero.
\end{lemma}
\begin{proof}
It suffices to consider real coefficients. Suppose at least one $P_i$
is nonzero and discard the zero terms. Multiplication
by a common $E_{a,v}$ is unit lower triangular on truncated coefficients,
with inverse multiplication by $E_{-a,-v}$. Shift the least variance to zero.
Let $\nu_{a,v}$ be the Gaussian measure of variance $v>0$ or the point mass at
$a$ if $v=0$. Form
\[
 T=\sum_i P_i(-\partial_x)\nu_{a_i,v_i},\qquad
 \langle(-\partial_x)^h\nu,g\rangle=\int g^{(h)}\dd\nu .
\]
The exponential and polynomial tests below are legitimate by Gaussian decay
and finite differentiation. The transform $\langle T,e^{zx}\rangle$ is the
shifted series. For a nonempty list we construct a real-rooted $Q$ of degree
at most $\sum_i(D_i+2)-2$ such that $QT$ is a nonzero positive measure.

First suppose $Q_0T_0$ is such a positive measure, where $T_0$ has the form
above and $Q_0$ is real-rooted of degree $h$. For $\tau>0$ and the centered
Gaussian density $\phi_\tau$,
\[
 (T_0*\phi_\tau)(x)=\phi_\tau(x)F(x/\tau),\qquad
 F(y)=\langle T_0,e^{yw-w^2/(2\tau)}\rangle_w .
\]
Differentiating the full test function gives
$Q_0(\partial_y)F(y)=\int e^{yw-w^2/(2\tau)}\dd(Q_0T_0)(w)>0$.
Each factor $\partial_y-c=e^{cy}\partial_y e^{-cy}$ leaves at least $s-1$
distinct zeros from any $s$ distinct real zeros, by Rolle's theorem. Thus $F$
has at most $h$ distinct real zeros and is nonzero. The product of the linear
factors at the sign changes of the convolution, with a suitable global sign,
is a new sign polynomial of degree at most $h$.

Induct on the number of nonzero terms. If all are at variance zero, keep one
index $i_*$, put $h_*=\deg P_{i_*}$, and take
\[
 Q(x)=\pm(x-a_{i_*})^{h_*}\prod_{i\ne i_*}(x-a_i)^{D_i+2}.
\]
The retained top derivative gives a nonzero point mass. All other terms vanish,
and $\deg Q\le \sum_i(D_i+2)-2$. Otherwise let $B$ index the positive
variances and $A$ the zero variances. Shift the variances in $B$ down by their
minimum, use the induction hypothesis on $B$, and convolve back. The preceding
step gives a sign polynomial $Q_B$ of degree at most $\sum_{i\in B}(D_i+2)-2$.
Multiplying it by $\prod_{i\in A}(x-a_i)^{D_i+2}$ annihilates the point
derivatives without changing the sign of the continuous part. This part
remains nonzero on an open interval. The induction is complete.

Since $\langle T,x^h\rangle=h![z^h]\langle T,e^{zx}\rangle$, the hypothesis
implies that $T$ annihilates every polynomial of degree at most $2m-2$.
In particular $\langle T,Q\rangle=0$, whereas $(QT)(\R)>0$. Convolving after shifting the minimum variance to zero also bounds
the number of distinct real zeros of a nontrivial combination of ordinary
positive-variance densities by $2m-2$ when $m_i=1$, including ties.
\end{proof}

\section{Transport for signed measures}\label{sec:transport}
On a bounded box in $\R^2$ use the distance
$\rho_1((a,v),(a',v'))=|a-a'|+\sqrt{|v-v'|}$. Combine equal atoms of a finite
real signed measure $\xi$ and discard zero coefficients. Set
\[
 e_h(\xi)=[z^h]\int E_{a,v}(z)\dd\xi,\qquad
 N_b(\xi)=\max_{0\le h\le b}|e_h(\xi)|,\qquad s_m=2m-2,\qquad a_m=\max(1,s_m).
\]
Let the Jordan masses be $u_i$ at positive points $x_i$ and $v_j$ at negative
points $y_j$, with totals $U,V$. Define
\[
 T_b(\xi)=|U-V|+\min_\gamma\sum_{i,j}\gamma_{ij}\rho_1(x_i,y_j)^b,
\]
where the minimum is taken over matrices satisfying
\[
 \gamma\ge0,\quad\gamma\mathbf1\le u,\quad\gamma^\top\mathbf1\le v,\quad
 \sum_{i,j}\gamma_{ij}=\min(U,V).
\]
A scaled product plan is feasible when $UV>0$. For $UV=0$ the plan is empty.
The feasible set is compact, so the minimum is attained.

\Needspace{5\baselineskip}
\begin{lemma}[Signed measures]\label{lem:U}
On each bounded box, for $\xi$ on at most $m$ points and every fixed integer
$J\ge s_m$,
\begin{equation}
 N_J(\xi)+T_{a_m}(\xi)\le C N_{s_m}(\xi). \label{eq:U}
\end{equation}
The constant depends only on the box, $m$ and $J$. There is no restriction on
total variation.
\end{lemma}
\begin{proof}
A bounded translation multiplies the series by a common exponential. Its
triangular coefficient map and inverse are uniformly bounded at fixed order.
Translation preserves $T_b$. Under $D_\delta(a,v)=(\delta a,\delta^2 v)$ with
$\delta>0$, $e_h$ acquires a factor $\delta^h$ and the same matrices are feasible.
Thus
\[
 T_b((D_\delta)_\#\xi)=|e_0|+\delta^b\{T_b(\xi)-|e_0|\}.
\]
The result holds for the zero measure. For one atom, the transport term is
$|e_0|$ and the coefficients on a bounded box give the result.

\stage{Normalization to diameter one}
We induct on the support bound $m$, allowing every bounded box and every
fixed truncation order at each step. Let $m\ge2$ and assume the assertion
for smaller support bounds. First consider measures of diameter one in
$[-1,1]^2$. If the bound fails there, choose a sequence $\xi_n$ for which
the ratio of the left side of \eqref{eq:U} to $N_{s_m}(\xi_n)$ diverges.
Lemma~\ref{lem:rank} makes the denominator positive. Pass to a subsequence
with a fixed number $h\le m$ of labeled points. Compactness of
$([-1,1]^2)^h$ gives convergence of their positions. The signed weights
need not be bounded. Since the maximum of the pairwise distances is
continuous, the limiting configuration still has diameter one.

Group points with the same limit $c_j$ into a cluster of size $m_j$.
There are at least two clusters, so $m_j<m$ for each $j$ and $\sum_j m_j=h$.
In each cluster subtract one of its points $c_{j,n}$ from all its points
and call the resulting signed measure $\xi_{j,n}$. Write
\[
 d_j=2m_j-2,\qquad B_{j,n}=N_{d_j}(\xi_{j,n}),\qquad
 B_n=\max_j B_{j,n}>0.
\]
A singleton contributes only a constant in its local coordinates. For a larger
cluster let $\delta$ be its diameter, tending to zero. The rescaled local
measure $\zeta=(D_{1/\delta})_\#\xi_{j,n}$ lies in the unit box. For
$\delta\le1$ we have
$N_{d_j}(\zeta)=\max_{s\le d_j}\delta^{-s}|e_s(\xi_{j,n})|
\le\delta^{-d_j}B_{j,n}$. Thus the induction hypothesis for $m_j$ gives,
for $d_j<t\le J$,
\begin{equation}
 |e_t(\xi_{j,n})|=\delta^t|e_t(\zeta)|
 \le C\delta^t N_{d_j}(\zeta)\le C\delta^{t-d_j}B_{j,n}. \label{eq:tail}
\end{equation}
The centering is essential. After division by $B_n$, all local low-order
coefficients lie in $[-1,1]$. Pass to a further subsequence on which these
finitely many coefficients converge. At least one limit has absolute value one.
The higher coefficients through $J$ vanish by \eqref{eq:tail}. Translating back,
\[
 \frac{1}{B_n}\int E_{a,v}(z)\dd\xi_n
 \ \longrightarrow\ \sum_j E_{c_j}(z)P_j(z)\pmod {z^{J+1}},
 \qquad \deg P_j\le d_j .
\]
Here $P_j(z)=\sum_{t=0}^{d_j}\beta_{jt}z^t$, with
$\beta_{jt}=\lim_n e_t(\xi_{j,n})/B_n$. Since $\max_{j,t}|\beta_{jt}|=1$,
these polynomials cannot all vanish. The centers $c_j$ are distinct, so
Lemma~\ref{lem:rank} gives a nonzero coefficient of order
at most $2h-2\le s_m$. Along the subsequence,
\begin{equation}
 N_{s_m}(\xi_n)\ge cB_n,\qquad N_J(\xi_n)\le C B_n. \label{eq:local}
\end{equation}
The constants here may depend on the subsequence. It remains to control the
transport cost by a constant multiple of $B_n$ along this same subsequence.

\stage{Balancing the clusters}
Use a minimizing partial plan within each cluster. Raising its power from
$a_{m_j}$ to $s_m$ costs at most a factor
$\max(1,D)^{s_m-a_{m_j}}$ on a box of diameter $D$. The total internal cost is
at most $C\sum_j B_{j,n}$. Subtract the row and column sums of the internal
plans from $u_i$ and $v_l$ to obtain residuals $u_i',v_l'$. Each cluster has
only one sign left, of mass $|e_0(\xi_{j,n})|\le B_{j,n}$. Write
$A=\sum_i u_i'$ and $B=\sum_l v_l'$. If $AB>0$, add the matrix
\[
 \gamma'_{il}=\frac{\min(A,B)}{AB}\,u_i'v_l'.
\]
Otherwise add zero. The added row and column sums do not exceed the
residual masses. If the internal plans move mass $g$ in total, then
$A=U-g$ and $B=V-g$. Hence
\[
 g+\min(A,B)=\min(U,V),\qquad
 A+B=\sum_j |e_0(\xi_{j,n})|\le mB_n .
\]
The extra transport costs at most $D^{s_m}\min(A,B)$ and the remaining
imbalance is $|A-B|$. Thus $T_{s_m}(\xi_n)\le C B_n$, contradicting
divergence by \eqref{eq:local}.
The diameter-one assertion follows uniformly.

\stage{Arbitrary scale}
For positive diameter $\delta\le D$ translate a support point to the origin,
obtaining $\eta$. Dilate by $D_{1/\delta}$ to get $\widetilde\xi$ of diameter
one in the unit box. We have
$N_{s_m}(\widetilde\xi)\le\max(1,\delta^{-s_m})N_{s_m}(\eta)$. Using only
the diameter-one result at the present support size yields
\begin{align*}
 |e_t(\eta)| &\le C\delta^t\max(1,\delta^{-s_m})N_{s_m}(\eta)
                  &&(s_m<t\le J),\\
 T_{s_m}(\eta)&\le |e_0|+ C\delta^{s_m}\max(1,\delta^{-s_m})N_{s_m}(\eta).
\end{align*}
Translate back to obtain \eqref{eq:U}. Lower scales inside each cluster were
covered by the induction on support size, with no restriction on their ratios.
\end{proof}

\subsection{Projection and lifting}
For the union of at most $m=i+j$ points, list all nonzero differences of means
normalized to unit vectors $x_h$ and all nonzero differences of covariances
normalized to unit Frobenius norm $A_l$. There is a unit vector $v$ with
\begin{equation}
 |v^\top x_h|\ge c_{m,d},\qquad |v^\top A_l v|\ge c_{m,d} \label{eq:direction}
\end{equation}
simultaneously. By polarization a symmetric matrix whose quadratic form
vanishes identically is zero. Thus every listed form is a nonzero real
polynomial and so is their product, since the polynomial ring has no zero
divisors. The product is nonzero at some real vector. Homogeneity allows
us to normalize this vector. For fixed list lengths,
the maximum over the sphere of the minimum absolute value is continuous in
the normalized lists by uniform continuity, and has a positive minimum on
their compact domain. There are finitely many lengths. Ignore empty lists
and take any direction if both are empty. In dimension one use $v=1$.
Compactness also allows a fixed finite menu of directions with half the bound.

\begin{proof}[Proof of the bound in Theorem~\ref{th:couple}]
The map $F_v(\mu,\Sigma)=(v^\top\mu,v^\top\Sigma v)$ is injective on the union
and satisfies $\rho_1(F_v(x),F_v(y))\ge c'\rho(x,y)$ by \eqref{eq:direction}.
Its range lies in $[-\sqrt d L,\sqrt d L]\times[l,u]$. For
$\xi=(F_v)_\#(G-H)$ and $h\le b$,
\[
 h!e_h(\xi)=\sum_{|\alpha|=h}\binom{h}{\alpha}v^\alpha
  (\E_{P_G}X^\alpha-\E_{P_H}X^\alpha),\qquad
 |h!e_h(\xi)|\le d^{h/2}\Delta_b.
\]
Apply \eqref{eq:U} with $m=i+j$. The positive and negative totals agree.
Add back the common mass at each point on the diagonal and lift the resulting
plan by injectivity. This gives \eqref{eq:star}. For powers greater than one,
canceling common mass first need not be optimal. Feasibility is sufficient.
The direction may depend on both laws and is used only in the proof.
\end{proof}

\section{Statistical upper bounds}\label{sec:est}
We now prove the upper bounds in Theorem~\ref{th:rates}. The estimator
fits raw moments and uses neither the target coordinate nor the loss order.
The distinction between the two critical orders enters when we convert
the transport bound to $W_p$ loss.

For the joint metric use $d_C\le\sqrt{\sqrt d(u-l)}\sqrt{d_C}$, so
$d_J\le C\rho$ on the box. With support bounds $i,j$ define
$q'_J=q'_M=2(i+j)-2$ and $q'_C=i+j-1$. Projecting the same plan in
\eqref{eq:star} bounds the $q'_T$ cost by $C\Delta_b$. Denoting the target
diameter by $D_T$, this gives, with $q'=q'_T$,
\begin{equation}
 W_p(T(G),T(H))^p\le
 \begin{cases}
 (C\Delta_b)^{p/q'},&p\le q',\\
 D_T^{p-q'}C\Delta_b,&p>q'.
 \end{cases} \label{eq:convert}
\end{equation}
The first bound follows from monotonicity of $L^p$ norms under the
coupling. The second uses $d_T^{p-q'}\le D_T^{p-q'}$ pointwise.

\stage{Measurable fitting}
For $k\ge2$ let $\widehat M$ be the vector of sample averages of all monomials
through $r=4k-2$ and put $Z=\norm{\widehat M-\Mcal_r(G)}_\infty$.
The closed weight simplex times $\Theta^k$ parametrizes $\G_k$,
allowing repetitions and zero weights. The moment map is polynomial on
this compact set. Fix a countable dense sequence of tuples and let $L_j$
be the maximum absolute residual at tuple $j$. Each $L_j$ is Borel in
the sample. The countable infimum $L_*=\inf_j L_j$ is Borel and equals
the unrestricted minimum by continuity. The first index $I$ attaining
accuracy $1/n$ exists and is measurable, since
\[
 \{I=j\}=\{L_j\le L_*+1/n\}\cap\bigcap_{a<j}\{L_a>L_*+1/n\}.
\]
Let $\widehat G$ be the corresponding law. The true tuple has residual
$Z$, so the triangle inequality gives
\begin{equation}
 \Delta_r(\widehat G,G)\le 2Z+1/n=:Z'. \label{eq:Z}
\end{equation}
Any measurable fit with this accuracy suffices.

\stage{A finite search}
For fixed $d,k$ one can achieve the same tolerance with a finite grid.
Use weights in multiples of $1/N$ summing to one, and divide the intervals
$[-L,L]$ and $[-u,u]$ into $N$ equal parts for the mean coordinates and the
$d(d+1)/2$ upper triangular covariance entries, respectively. Reflect
the entries across the diagonal and keep only feasible matrices.
Round the first $k-1$ weights down, assigning the remainder to the last
weight. The mean coordinates can be rounded directly.

To approximate a covariance on the boundary, first replace $\Sigma$ by
$(1-\lambda)\Sigma+\lambda(l+u)I/2$, with
$\lambda=2du/[N(u-l)]\le1$. Its eigenvalues are at least $du/N$ from
both spectral bounds. Rounding to the nearest grid entries changes the
matrix by at most $du/N$ in Frobenius norm, hence also in operator norm.
The rounded matrix is feasible and the total approximation error is
$O(1/N)$. The moment map has bounded derivative on the compact convex
parameter set, so every moment vector is approximated within $C/N$ in
maximum norm. Taking $N=\lceil C' n\rceil$ for a sufficiently large fixed
$C'$ and minimizing the residual with a fixed rule for ties gives
\eqref{eq:Z}. The number of candidates is
\[
 O\!\left(n^{\,k-1+k[d+d(d+1)/2]}\right)
\]
for fixed $d,k$. The exponent grows quadratically with the dimension.

\stage{Fluctuations of the empirical moments}
For any fixed truncation and each $t>0$,
$\sup_G\E Z^t\le C_t n^{-t/2}$. All moments of $X$ of fixed order are
uniformly bounded since conditionally $X=\mu+\Sigma^{1/2}Y$ with $Y$ standard
normal. For a multi-index $\alpha$ set $Y_i=X_i^\alpha-\E X_i^\alpha$.
Choose an integer $h$ with $2h\ge\max(2,t)$ and expand
$\E(\sum_iY_i)^{2h}$. If an index $i$ occurs just once, independence
factors out $\E Y_i=0$.
At most $h$ distinct indices can remain, giving $O_h(n^h)$ terms with
uniformly bounded expectation by H\"older's inequality. Divide by $n^{2h}$,
sum over the fixed number of coordinates and apply power means.

With $i=j=k$, \eqref{eq:convert} gives the two samplewise bounds
$W_p\le C_p(Z')^{1/Q}$ and $W_p^p\le C'_p(Z')^{p/Q}$.
Both exponents lie in $(0,1]$. Taking expectations separately gives the two
upper bounds of Theorem~\ref{th:rates}. At $p=q_T(k)$ the second exponent is
exactly one. Expectations concern measurable distances, so no measurable
selection of the proof coupling is necessary.

\stage{One atom}
Project the sample mean onto its box to obtain $\widehat\mu$. Project
$n^{-1}\sum X_iX_i^\top-\widehat\mu\widehat\mu^\top$ in Frobenius norm onto
the covariance box. The projections are nonexpansive by closed convexity,
and
$\norm{\widehat\mu\widehat\mu^\top-\mu\mu^\top}_F
 \le2\sqrt d L\norm{\widehat\mu-\mu}_2$.
The joint distance is bounded by a fixed multiple of the first two sample
moment errors. Between point masses $W_p$ equals the ground distance, so the
noise bound at $t=1,p$ gives the desired expectations.

\section{Moment matching with distinct means and variances}\label{sec:fibre}
To obtain a lower bound for the mean marginal, moment matching must leave
a detectable difference between the two distributions of means. We impose
the stronger requirement that the sets of means be disjoint, and we do
the same for the variances. The freedom to prescribe the two support sizes
will also give sharpness of Theorem~\ref{th:couple} for unequal $i$ and $j$.

\Needspace{5\baselineskip}
\begin{theorem}[Two prescribed support sizes]\label{th:distinct}
Let $a_+,a_-\ge1$ be integers with $m=a_++a_-\ge3$. There exist two
univariate Gaussian mixtures of precisely these sizes, with positive weights,
such that all $m$ means are distinct and all $m$ variances are distinct.
Their moments agree through degree $2m-3$ and differ in degree $2m-2$.
The means and variances can be placed in any prescribed nonempty open intervals
for the two coordinates, the latter interval positive.
\end{theorem}
\begin{proof}
Work first with unnormalized signed weights and formal real variances.
Write $M_h=\sum_i w_iH_h(a_i,v_i)$ and $q=2m-2$.
In addition to distinct means and nonzero weights we maintain
\[
 M_0=\cdots=M_{q-1}=0,\quad M_q>0,\qquad
 J=\partial_y(M_0,\ldots,M_{q-1})\ \text{invertible},
\]
where $y$ consists of $q$ actual weight or mean coordinates with all variances
fixed. The generating function gives $H_0=1$, $H_1=a$,
$H_{h+1}=aH_h+hvH_{h-1}$ and $\partial_a H_h=hH_{h-1}$.

\stage{Starting configuration}
In $(a,v,w)$ coordinates take
$(0,0,1),(-1,-1,-1/2),(1,-1,-1/2)$. The transform
$1-e^{-z^2/2}\cosh z=z^4/12+O(z^6)$ gives $M_4=2$.
The raw-moment derivative with respect to the last two weight--mean pairs is
\[
 J=\begin{pmatrix}
 1&0&1&0\\ -1&-1/2&1&-1/2\\ 0&1&0&-1\\ 2&0&-2&0
 \end{pmatrix},\qquad \det J=4.
\]

\stage{Adding one atom}
Put $P_h(x)=H_h(x,-1)$, the probabilists' Hermite polynomial.
It is monic and $P_{h+1}=xP_h-P'_h$. Starting from $P_1=x$, the signs
of $-P'_h$ alternate at the simple real zeros of $P_h$ and force one root of
$P_{h+1}$ in each gap and in each exterior interval, using the signs at
infinity. Thus all roots are real and simple. Parity follows by induction.
Let $x_1>x_2$ be the two largest roots of $P_{q+1}$. Both are positive
since $q+1$ is odd and at least five. Simplicity and monicity give
$P'_{q+1}(x_1)>0>P'_{q+1}(x_2)$, so $P_q(x_1)>0>P_q(x_2)$.

Allow the old coordinates $y$ to vary, multiply the old means and variances
by $\eps$ and $\eps^2$, and add $(x,-1,\eps^q c)$. The new moments are
$\widetilde M_h=\eps^h M_h(y)+\eps^q cP_h(x)$. For $\eps>0$ divide row $h$
by $\eps^{\min(h,q)}$. This gives a polynomial extension to zero, with rows
\[
 F_h=\begin{cases}
 M_h(y)+\eps^{q-h}cP_h(x),&0\le h<q,\\
 M_q(y)+cP_q(x),& h=q,\\
 \eps M_{q+1}(y)+cP_{q+1}(x),& h=q+1 .
 \end{cases}
\]
At $\eps=0$ use the old solution $y_0$, choose either of the two roots
$x_*$ and take $c_*=-M_q(y_0)/P_q(x_*)$. The largest root adds a negative
weight, the second largest a positive one. The full derivative in $(y,c,x)$
at this solution is
\[
 \begin{pmatrix}
 J&0&0\\
 \partial_y M_q & P_q(x_*)& c_*P'_q(x_*)\\
 0&0&c_*(q+1)P_q(x_*)
 \end{pmatrix}.
\]
The lower right block has determinant $c_*(q+1)P_q(x_*)^2\ne0$.
The real analytic implicit function theorem gives an exact solution curve.
For small positive $\eps$ the derivative remains invertible and signs
persist. Old means remain distinct in unscaled coordinates and their scaled
values tend to zero, away from $x_*>0$.

\stage{Restoring actual coordinates}
Fix one such positive $\eps$. The diagonal map $A$ from $(y,c,x)$ to the
selected actual coordinates scales old weights by one, old means by $\eps$,
$c$ by $\eps^q$ and $x$ by one. For
$B=\operatorname{diag}(\eps^{\min(h,q)})_{h=0}^{q+1}$, the actual moment
Jacobian is $B(D F)A^{-1}$. Both diagonal matrices are invertible at this
fixed $\eps$. Further,
\[
 \eps^{-q}\widetilde M_{q+2}
 =\eps^2 M_{q+2}(y)+cP_{q+2}(x)
 \longrightarrow -(q+1)c_*P_q(x_*)=(q+1)M_q(y_0)>0 .
\]
Choose $\eps$ small enough for all the open conditions before proceeding.

\stage{Counts and perturbation}
Starting from one positive and two negative weights, add any required
sequence of signs when $a_-\ge2$. For equal target counts, add a positive atom
when the current support size $m$ is odd and a negative atom when it is even.
If $a_-=1$, perform the construction with the counts interchanged, reversing
the signs after the final perturbation and normalization. Only nonvanishing
of the first unmatched moment matters at that point.

At the last solution, still before normalization, take all formal variances
as free external parameters. The invertible derivative in the selected
weight and mean coordinates solves the first $2m-2$ equations in a full
neighborhood of these variances. Avoid the finitely many hyperplanes of
equal variances while retaining the strict signs, mean inequalities and
nonzero next moment. A common variance shift makes every variance positive
and preserves the first nonzero row. Since $M_0=0$, the positive and negative
total masses agree in absolute value and are positive. Divide both sides
by this common mass. Now fix the resulting template $(a_i,v_i)$.
Choose interior points $\mu_0,v_0$ with respective neighborhoods of radii
$\delta_1,\delta_2>0$ contained in the prescribed intervals. Take
\[
 0<t<\min\left\{\frac{\delta_1}{1+\max_i|a_i|},
             \sqrt{\frac{\delta_2}{1+\max_i|v_i|}}\right\}.
\]
The map $(a,v)\mapsto(\mu_0+ta,v_0+t^2v)$ places every point in the
required rectangle and preserves both sets of strict inequalities.
It sends the signed generating function $F(z)$ to
$E_{\mu_0,v_0}(z)F(tz)$, multiplying the first nonzero moment difference
by $t^{2m-2}$.
\end{proof}

\begin{corollary}[Worst-case order]\label{cor:order}
For $k\ge2$, the smallest sufficient order of consecutive raw moments in
one dimension is $4k-2$, even for exactly $k$ components with distinct means
and distinct variances, and even for recovering just one marginal.
Conjecture 7.2 of Gandhi and Borns-Weil \cite{GB} fails for every $k\ge3$.
\end{corollary}
\begin{proof}
Sufficiency follows from Lemma~\ref{lem:rank} with simple nodes. For necessity
take $a_+=a_-=k$ in Theorem~\ref{th:distinct}. Both marginals differ and the
visible laws differ in moment $4k-2$. For $k\ge3$ we have $4k-3\ge3k$.
At $k=2$ the proposed $3k$ equals six and is sufficient.
\end{proof}
Distinctness here imposes no prescribed quantitative separation. For one atom
the mean requires one moment and the variance requires two. This explains
the exception $m=2$ in Theorem~\ref{th:distinct}.

\section{Sharpness and statistical lower bounds}\label{sec:lower}

\stage{Sharpness of the transport bound}
For $i+j\ge3$ fix the two laws from Theorem~\ref{th:distinct} with counts $i,j$.
Replace each $(a,v)$ by $(ta,v_0+t^2 v)$ with $l<v_0<u$ and $t>0$ small.
The difference series becomes $E_{0,v_0}(z)$ times the old series evaluated
at $tz$. With $b=2(i+j)-2$, $\Delta_{b-1}=0$ and $\Delta_b=c t^b$ for
a fixed $c>0$. Any higher fixed finite truncation gives $O(t^b)$.
Every cross-pair has mean distance at least $c_1t$ and variance distance
at least $c_2t^2$ for positive constants, since the finite supports in
each coordinate are disjoint. This proves both sharpness assertions in
Theorem~\ref{th:couple}. Embed in higher dimensions by adjoining independent
$N(0,v_0)$ coordinates common to all terms. Mixed moments factor, ground
distances are preserved, and the statistical comparisons below are unchanged.

\stage{Testing}
Use $H^2(P,Q)=\int(\sqrt f-\sqrt g)^2$ without the factor $1/2$. Then
$\TV(P,Q)\le H(P,Q)$ and $H^2(P,Q)\le\chi^2(P,Q)=\int(f-g)^2/g$.
Multiplication of affinities yields
\[
 H^2(P^n,Q^n)=2\{1-(1-H^2(P,Q)/2)^n\}\le nH^2(P,Q).
\]
If $H^2\le C\lambda^{2b}$, choose $\lambda=c n^{-1/(2b)}$ with $c$ small
enough for the box and $Cc^{2b}\le1/4$. Then $\TV(P^n,Q^n)\le1/2$.
If the two target laws have $W_p$ distance $A$, a test choosing the target
closer to the estimate incurs error only if the loss in distance is at least
$A/2$. Its two error probabilities sum to at least $1-\TV(P^n,Q^n)$. For
every law-valued estimate, and $a=1$ or $a=p$,
\begin{equation}
 \max_{\ell=0,1}\E_\ell W_p(\widehat T,T_\ell)^a
 \ge \tfrac12(1-\TV(P^n,Q^n))(A/2)^a . \label{eq:test}
\end{equation}
Only $W_p$ needs a triangle inequality.

\stage{A common remainder estimate}
We give the analytic step that links moment matching to testing. Consider
finitely many univariate Gaussian density paths $\phi_{\mu(\lambda),v(\lambda)}$
with polynomial parameters passing through $(0,v_0)$ at zero. On a sufficiently
small common interval take $0.9v_0\le v(\lambda)\le1.1v_0$ and bounded means.
Write $\phi_v=\phi_{0,v}$ and put $v_-=0.8v_0$, $v_+=1.2v_0$. Comparing
quadratic exponents and differentiating gives
\[
 c\phi_{v_-}\le \phi_{\mu,v}\le C\phi_{v_+},\qquad
 |\partial_\lambda^j\phi_{\mu,v}(x)|\le C_j(1+|x|^{2j})\phi_{v_+}(x).
\]
For example, the log ratio to the narrower density has a uniformly positive
quadratic coefficient and bounded lower coefficients. Each logarithmic
derivative in the path variable is a quadratic polynomial in $x$ with bounded
coefficients. Since $v_+<2v_-$,
$\int(1+|x|^{2b})^2\phi_{v_+}^2/\phi_{v_-}\dd x<\infty$.
If two fixed-weight probability mixtures of these paths have identical
density Taylor coefficients through $b-1$, Taylor's integral remainder
bounds their difference by $C|\lambda|^b(1+|x|^{2b})\phi_{v_+}(x)$.
The denominator is at least $c\phi_{v_-}$, so
$\chi^2=O(|\lambda|^{2b})$.

\subsection{Colliding components with distinct means}\label{sec:L1}
Use the two fixed templates of sizes $k,k$ from Theorem~\ref{th:distinct}.
All choices made inside the existence proof are fixed before $n$ varies.
The heat identities $\partial_\mu\phi=-\partial_x\phi$ and
$\partial_v\phi=\partial_x^2\phi/2$ give
\begin{align*}
 [t^h]\phi_{ta,v_0+t^2 v}
 &=\sum_{i+2j=h}\frac{a^iv^j}{i!j!}
   (-\partial_x)^i(\partial_x^2/2)^j\phi_{v_0}
 =\frac{H_h(a,v)}{h!}(-\partial_x)^h\phi_{v_0}.
\end{align*}
After summation over atoms, the coefficient of $t^h$ in the density
difference is the difference of the templates' $h$-th moments multiplied by
$(-\partial_x)^h\phi_{v_0}/h!$. Theorem~\ref{th:distinct} makes this coefficient
zero for each $h<r=4k-2$. The remainder bound therefore gives $H^2\le Ct^{2r}$.
The marginal distances are the fixed template distances multiplied by $t$
for means and $t^2$ for variances. Projection bounds the joint distance
below by the mean distance. Choose $t=c n^{-1/(2r)}$.
Equation~\eqref{eq:test} gives lower bounds $c_a n^{-a/(2r)}$ for the joint
and mean laws, and $c'_a n^{-a/(2s)}$ for the covariance law, with $s=r/2$.
These pairs already have distinct coordinates within each law.

\subsection{A lower bound using only variance mixtures}\label{sec:L2}
Put $s=2k-1$, use zero means and take variances $v_0+jh$ for $0\le j\le s$.
Split even and odd $j$ into the two laws, assigning weights
$\binom{s}{j}/2^{s-1}$. Each side has $k$ atoms and mass one by the binomial
theorem. Choose $h$ sufficiently small for the box and the remainder estimate.
The signed sum $\sum_j(-1)^j\binom{s}{j}A(j)$ equals $(-1)^s$ times the
$s$-th forward difference at zero. It vanishes on polynomials of degree below $s$
and gives $(-1)^s s!$ on $A(j)=j^s$.
The density coefficient of $h^b$ is $j^b\partial_v^b\phi_{v_0}/b!$.
The remainder estimate therefore gives $H^2\le C h^{2s}$. Every cross-pair
has variance distance between $h$ and $sh$, so $h=c n^{-1/(2s)}$ gives the
covariance lower bound by \eqref{eq:test}. The two mean laws coincide.
Here the first unequal moment has exact absolute difference
\[
 \Delta_{2s}=(2s-1)!!\,s!\,h^s/2^{s-1},
\]
by the formula for the even moments of a centered Gaussian.

\subsection{Perturbing the mixing weights}\label{sec:L3}
Fix $k\ge2$ interior atoms with all first-coordinate means distinct and all
first-coordinate variances distinct. In one law set all weights to $1/k$, in
the other change two by $+\eta,-\eta$ for $\eta=c/\sqrt n$ with $c<1/(2k)$.
Write $Q_0,Q_\eta$ for the original and perturbed laws of the label and
observation, and $P_0,P_\eta$ for their observation marginals. Since
$(dP_\eta/dP_0)(X)=\E_{Q_0}[dQ_\eta/dQ_0\mid X]$, conditional Jensen gives
\[
 \chi^2(P_\eta,P_0)\le\chi^2(Q_\eta,Q_0)
 =\frac{\eta^2}{1/k}+\frac{(-\eta)^2}{1/k}=2k\eta^2 .
\]
A sufficiently small $c$ keeps product total variation at most $1/2$.
In each target at most $1-\eta$ of the mass can stay on the diagonal.
If $a_T>0$ is the minimum target separation, then
$a_T\eta^{1/p}\le W_p\le D_T\eta^{1/p}$.
Equation~\eqref{eq:test} gives $c_p n^{-1/(2p)}$ for $R_{T,p}$ and
$c'_p n^{-1/2}$ for $S_{T,p}$. Taking the larger of this and the relevant
collision lower bound proves the asserted orders at every finite $p$.
Deterministically, $\Delta_r=O(\eta)$ forces the power on $\Delta_r$ in
any bound for $W_p^p$ to be at most one. The collision pairs also force it to
be at most $p/q_T(k)$. Both restrictions are met in \eqref{eq:convert}.

\stage{A single component and exact support size}
Compare $N(0,v_0)$ separately to $N(h,v_0)$ and $N(0,v_0+h)$. The remainder
estimate with $b=1$ gives $H^2=O(h^2)$. The relevant point masses are distance
$h$ apart, so $h=c/\sqrt n$ gives the single-atom lower bounds.

Finally, for each fixed $n$ and finite $p$, any law in $\G_k$ can be
approximated by exactly $k$ atoms with both coordinates separately distinct.
Split the positive weights into $k$ positive pieces in total. Move each
atom a fraction $\delta\in(0,1)$ toward $(0,(l+u)I/2)$. This leaves at
least $\delta L$ of slack in each mean coordinate and $\delta(u-l)/2$
in the spectral constraints. Perturb the first mean coordinate and the
first diagonal covariance entry by less than half their respective
slacks. Each previously chosen atom forbids at most one shift in each
coordinate, so the shifts can be chosen successively. As $\delta\downarrow0$
the coupling that tracks the split pieces gives convergence in every
finite $W_p$. The sample laws converge in total variation by pointwise
continuity of the densities and a uniform integrable Gaussian envelope.
estimator the losses are bounded and uniformly continuous in the true target
by the triangle inequality and continuity of the power on a compact interval.
Thus the suprema agree before taking the infimum. This proves
Theorem~\ref{th:rates}.

\section{Adaptation to the number of atoms}\label{sec:adapt}
Fix a known upper bound $K\ge2$ and write $\tau=n^{-1/2}$. A rule that is
optimal on the largest class need not adapt to a smaller one. The single
Gaussian is exceptional. We distinguish two requirements on the same rule.

\Needspace{5\baselineskip}
\begin{theorem}[Requiring the one-atom rate]\label{th:adaptone}
For any fixed $P_*\ge1$ there is one joint estimate in $\G_K$ such that,
for every target, every fixed $1\le p\le P_*$ and $a=1,p$,
\begin{equation}
 \sup_{G\in\G_j}\E W_p(T(\widehat G),T(G))^a\ \lesssim\
 \begin{cases}
 n^{-a/2}, &j=1,\\
 n^{-a/(2q_T(j))}, &2\le j\le K,\ p<q_T(j),\\
 (\log(en)/n)^{a/(2p)}, &2\le j\le K,\ p\ge q_T(j).
 \end{cases} \label{eq:adone}
\end{equation}
For $a=1$ the rule with $P_*=1$ works for every fixed finite $p$.
Each order is sharp among sequences of estimators achieving the first line for
the specified $T,p,a$.
\end{theorem}
\begin{proof}
\startstep{A constrained lower bound}
The first two lower bounds follow from Theorem~\ref{th:rates}.
For the third we use a constrained risk argument as in \cite{DR}. Fix an interior single atom $G_0$.
Choose a probability law $B$ on $j-1$ fixed interior points, with distinct
means and covariances also separated from the respective coordinates of $G_0$.
Choose covariances sufficiently close to $\Sigma_0$ so
$2\Sigma_i^{-1}-\Sigma_0^{-1}\succ0$ for every new point. Gaussian integration
and convexity give $D=\chi^2(P_B,P_{G_0})<\infty$. Set
$G_\delta=(1-\delta)G_0+\delta B$ with $\delta=c\sqrt{\log n/n}$.
The target distance is at least $b\delta^{1/p}$ for some fixed $b>0$.
Let $E$ be the event that the estimated target is at least $b\delta^{1/p}/2$
from the baseline. If the first line holds even at $G_0$ alone, then
\[
 P_0^n(E)\le C n^{-a/2}\delta^{-a/p},\qquad
 P_\delta^n(E)\le\big\{(1+D\delta^2)^n P_0^n(E)\big\}^{1/2}.
\]
Here $P_\delta=P_{G_\delta}$, and the second inequality is Cauchy--Schwarz
using the exact likelihood-ratio second moment. Since $p\ge q_T(j)>1$,
choose $Dc^2<a(1-1/p)/2$. Then $P_\delta^n(E)=o(1)$, and on the complement
the error at the alternative is at least $b\delta^{1/p}/2$. This proves
necessity, including at the threshold and for exactly $j$ atoms.

\stage{Selection followed by refitting}
Use all moments through $r_K=4K-2$. For selection only, use coordinatewise
medians of $B_n$ independent block means with $B_n$ odd and proportional to
$\log(en)$, with a sufficiently large coefficient depending on $P_*$. Use
blocks of size $\lfloor n/B_n\rfloor\ge n/(2B_n)$ and ignore the remainder.
For the finitely many insufficient sample sizes choose any fixed rule.
Let $V$ bound all the coordinate variances, $h=4\sqrt{VB_n/n}$, and let
$Z_*$ be this median vector. By Chebyshev each block fails at a given
coordinate with probability at most $1/8$. The median then fails with
probability at most $2^{B_n}(1/8)^{B_n/2}$. Taking a union over coordinates,
$\norm{Z_*-\Mcal_{r_K}(G)}_\infty\le h$ except with probability
$O(n^{-P_*/2-1})$.

Select the least $i\le K$ for which the infimum moment residual to $Z_*$
over $\G_i$ is at most $h$, defaulting to $K$. The infimum is measurable by
the dense sequences used in Section~\ref{sec:est}. On the selected class fit
the ordinary full-sample empirical moments to tolerance $1/n$. Let $Z$ be
their maximum error. On the good event $i\le j$ for $G\in\G_j$.
If $i=j$, \eqref{eq:Z} applies, with the Lipschitz inverse of the first two
moments when $i=j=1$. If $i<j$, compactness supplies a witness in $\G_i$ whose
moments differ from the truth by at most $2h$. Comparing the refit with this
witness bounds its moment difference to the truth by $2h+2Z+1/n$.
Apply \eqref{eq:convert} with bounds $i,j$. The new exponent $q'$ is strictly
below $q_T(j)$, so this event contributes at most
\[
 C\{\log(en)/n\}^{a/(2\max(p,q'))}.
\]
When $p<q_T(j)$ the strict power gain absorbs the logarithm. All expectations
here bound the event-restricted terms by unconditional moment bounds. There
is no conditioning on a selected model. Sum over finitely many orders and
use the diameter on the failure event. For $a=1$ the same failure probability
at $P_*=1$ suffices for all fixed $p$.
\end{proof}

\stage{Simultaneous control of all fixed powers}
Suppose a single rule has $\E_{G_0}W_P^P\le C_P n^{-P/2}$ for every fixed finite
$P$.
For any fixed $p\ge q_T(j)$ it cannot meet even the $a=1$ bound in the last
line of \eqref{eq:adone}. Indeed, fix an arbitrarily large $c$ in the preceding
alternative. Since $W_P\ge W_p$ for $P\ge p$, Markov's exponent at the
baseline can be made $P(1-1/p)/2>Dc^2$. The lower bound normalized by the
last line of \eqref{eq:adone} is at least $(b/2)^a c^{a/p}(1-o(1))$.
Take $n\to\infty$ first and then increase $c$. Conversely, let
$b_n\to\infty$ with $b_n=n^{o(1)}$, and take $B_n$ to be the smallest odd
integer at least $b_n\log(en)$. The preceding procedure then works for every
fixed finite $p$ and both losses, with $\log(en)$ replaced by $b_n\log(en)$
in the last line of \eqref{eq:adone}. The first two lines are unchanged.

\subsection{Simultaneous rates from order two onward}
\Needspace{5\baselineskip}
\begin{theorem}[Adaptation without a singleton constraint]\label{th:adapt}
There is one estimate $\widehat G_{\rm ad}\in\G_K$, independent of $p$,
whose projections attain both rates of Theorem~\ref{th:rates} on each
$\G_j$, $2\le j\le K$, with $k$ replaced by $j$. There is no logarithmic
loss. These classes include point masses, on which we impose no separate parametric rate.
\end{theorem}

We first obtain a law on at most $1+K(K-1)/2$ points, then reduce its
support without losing any of the rates. The moment order $2(i+j)-2$ in
Theorem~\ref{th:couple} is important in both steps.

\Needspace{5\baselineskip}
\begin{lemma}[Common realization]\label{lem:multi}
On an $N$-point metric space $(X,d_0)$ with $N\ge2$, any finite family of
laws $G_i$ admits a simultaneous realization $X_i$ such that, for every
pair and every real $b\ge1$,
\begin{equation}
 \E d_0(X_i,X_j)^b\le (N-1)^{b+1} W_b(G_i,G_j;d_0)^b . \label{eq:multi}
\end{equation}
\end{lemma}
\begin{proof}
Join points at distance at most $t$ and use connected components as blocks.
Let $u(x,y)$ be the first threshold at which $x,y$ share a block. Simple
paths give $u\le d_0\le(N-1)u$. The finitely many partitions are nested.
Recursively order subblocks within each block, obtaining one order in which
all blocks at all levels are intervals. Realize all laws by their quantiles
in that order using one uniform $U\in(0,1)$.

At a fixed level the probability of occupying different blocks is at most
the sum of the absolute differences of all proper block-prefix masses.
Indeed, a mismatch separates some prefix, whose indicators are nested
threshold events in $U$. Each difference is at most the total variation
between the block-mass vectors. Every coupling $\pi$ crosses blocks with
probability at least this total variation. Hence
$\Prob\{u(X_i,X_j)>t\}\le(N-1)\pi\{u(x,y)>t\}$.
Integrate against $bt^{b-1}\dd t$, use both comparisons with $d_0$, and
minimize over $\pi$. The one-point case is trivial.
\end{proof}
For other results on approximate pairwise couplings see \cite{LA}. Here
the finite-space construction allows all the exponents in the same realization.

\stage{Selecting an atom at each quantile}
Set $r_i=4i-2$ for $2\le i\le K$. For each $i$ fit $G_i\in\G_i$ to
all ordinary sample moments through the common order $r_K$ with tolerance
$1/n$. Write
\[
 \eps_i=\tau+\norm{\Mcal_{r_K}(G_i)-\widehat M}_\infty,
 \qquad A_i=\eps_i^2/\tau .
\]
Conditionally on the data, use Lemma~\ref{lem:multi} on the union of
supports with $d_0=\rho$.
For $b=(r_i+r_j)/2=2(i+j)-2$, \eqref{eq:star} implies
\[
 \E_U\rho(X_i,X_j)^b\le C(\eps_i+\eps_j)\le 2C\sqrt{A_i A_j}
\]
since $\eps_i,\eps_j\ge\tau$. Define, with the empty maximum zero,
\[
 B(U)=\max_{i<j}\frac{\rho(X_i,X_j)^{(r_i+r_j)/2}}{\sqrt{A_iA_j}},
 \qquad b_i(U)=(B(U)A_i)^{1/r_i}.
\]
The sum over pairs bounds $\E_U B$ by a fixed constant.
We have $\rho(X_i,X_j)\le\max(b_i,b_j)$, since otherwise multiplying the
two strict inequalities at exponents $r_i/2,r_j/2$ contradicts the definition
of $B$. Let $Y$ be the $X_i$ with smallest $b_i$, breaking ties by index.
Then $\rho(Y,X_i)^{r_i}\le B A_i$ for every $i$. The conditional law
$\nu=\mathcal L_U(Y)$ satisfies
\begin{equation}
 W_{r_i}(\nu,G_i;\rho)^{r_i}\le C A_i\qquad(2\le i\le K). \label{eq:prelim}
\end{equation}
There are at most $\sum_{i=2}^K(i-1)$ internal breakpoints in the common
quantile partition. The selection is constant on each open interval.
Outputting the conditional law needs no randomization. The fits lie in
countable sets, so orders and breakpoints can be fixed for each tuple.
All remaining comparisons, interval lengths and finite sums are measurable.

\subsection{Reduction to at most \texorpdfstring{$K$}{K} atoms}
Normalize the auxiliary distance to
$d_*=\rho/\max(1,\diam_\rho\Theta)$. All its values are at most one.

\Needspace{5\baselineskip}
\begin{lemma}[A bound at a marked atom]\label{lem:product}
If $G,H$ have $i,j$ atoms, respectively, then for each $x\in\supp G$,
\begin{equation}
 G\{x\}\,d_*(x,\supp H)^{2(i-1)}
       \prod_{y\in\supp H}d_*(x,y)^2
 \le C\Delta_{2(i+j)-2}(G,H). \label{eq:product}
\end{equation}
Use $0^0=1$. One can increase $i$ to an upper bound and use any larger
moment truncation while retaining only actual atoms in the product.
\end{lemma}
\begin{proof}
A shared marked point gives zero. First work in one dimension with arbitrary
nonzero finite positive measures on both sides, $\rho_1$ and $N_{2(i+j)-2}(G-H)$.
Induct on $m=i+j$. Translate $x$ to zero and reduce to diameter one.
The left side is homogeneous of degree $2m-2$ in parabolic distance, so
scaling back uses exactly the bounded factor from Lemma~\ref{lem:U}.
Zero diameter is trivial. For $m=2$ the assertion at diameter one follows
directly from \eqref{eq:U}, since the smaller mass is transported distance
one and any excess is paid by the zeroth row.

In a hypothetical sequence of diverging ratios at diameter one, group the
labeled points by common limits, counting a point once for each side on
which it occurs. There are at least two clusters. Estimate \eqref{eq:local}
continues to hold with these counts. Indeed, after cancellation the local
support sizes are at most the indicated counts, so \eqref{eq:tail} holds by
Lemma~\ref{lem:U}. For zero local diameter every positive-order local
coefficient vanishes. A zero cluster contributes nothing. At least the
marked cluster is nonzero since the marked atom is unshared. Normalizing
by the largest local norm and applying Lemma~\ref{lem:rank} gives
\eqref{eq:local} as before.

Let $i',j'$ be the two counts in the marked cluster, centered at $x$.
If $j'=0$ its zeroth coefficient dominates $G\{x\}$. Otherwise apply the
induction hypothesis on that cluster. The global nearest distance is no
larger than the local one, and all extra factors are at most one.
In either case the left side is bounded by a constant times the marked
local norm, hence by the global norm along the subsequence. This excludes
divergence. Finally project by \eqref{eq:direction} to retain all distances
up to a constant and lift the bound using the projected moment formula.
\end{proof}

\Needspace{5\baselineskip}
\begin{lemma}[Deletion]\label{lem:delete}
Use the fits and residuals above. If a finite law $\nu$ on more than $K$
points satisfies $W_{r_i}(\nu,G_i;d_*)^{r_i}\le C_0 A_i$ for all $2\le i\le K$,
put $w_x=\nu\{x\}$ and $d_x=d_*(x,\supp\nu\setminus\{x\})$. Then
\begin{equation}
 \min_{x\in\supp\nu}\ w_x\max_{2\le i\le K}\frac{d_x^{r_i}}{A_i}\le C_1,
 \label{eq:delete}
\end{equation}
where $C_1$ depends only on $C_0$ and the fixed model constants including $K$.
\end{lemma}
\begin{proof}
For $i\le j$, nested candidate classes and the $1/n$ tolerance give
$\eps_j\le \eps_i+1/n$, hence
$\Delta_{2(i+j)-2}(G_i,G_j)\le 3\eps_i$.
Combine masses at coincident points, so $d_x>0$ for every support
point. Let $i(x)$ be the smallest maximizing index in \eqref{eq:delete}.
For $h>i$ the ratio of the two scores at distance $s>0$ is
$(A_i/A_h)s^{4(h-i)}$, strictly increasing in $s$. Thus $i(x)$ is
nondecreasing in $d_x$, with equal distances receiving equal labels.

Suppose every weighted maximum exceeds a sufficiently large constant $M$.
If $i(x)=i$, the closed ball of radius $d_x/8$ around $x$ must have $G_i$
mass at least $w_x/2$. Otherwise every coupling pays at least
$(w_x/2)(d_x/8)^{r_i}>C_0 A_i$ for large enough $M$, uniformly in $i$.
Thus some $G_i$ atom $a$ in this ball has mass at least $w_x/(2i)$.
For distinct $x,y$,
\[
 d_*(x,y)\ge\max(d_x,d_y)>(d_x+d_y)/4.
\]
Consequently the closed balls of radii $d_x/4$ are pairwise disjoint.

We claim that $S_j=\{x:i(x)\le j\}$ has at most $j$ points. For $j=2$,
each such ball contains an atom of $G_2$ and there are at most two such
atoms. Suppose the claim holds at smaller indices and $|S_j|\ge j+1$.
Call a point covered if its $d_x/4$ ball contains an atom of $G_j$.
At most $j$ points are covered, including every point labeled $j$.
Among the uncovered points in $S_j$ choose $x$ of largest label $i=i(x)$.
Then $i<j$ and all points of higher label in $S_j$ are covered.
For $1\le t\le j-i$, the induction hypothesis shows that at most $i+t-1$
points in $S_j$ have label below $i+t$. Thus at least $j-i-t+1$ have
label at least $i+t$. Select the $j-i$ points with largest labels and
list them as $y_1,\ldots,y_{j-i}$ in increasing order of label, breaking
ties by increasing distance. By the count just proved and the monotonicity
of $i(x)$ in $d_x$,
\[
 h_t=i(y_t)\ge i+t,\qquad
 d_{y_1}\le\cdots\le d_{y_{j-i}} .
\]
Choose a covering atom $b_t$ of $G_j$ for each $y_t$. Disjointness makes
them distinct. Since $x$ is uncovered, each atom of $G_j$ is at distance
at least $d_x/8$ from the atom $a$ of $G_i$ chosen near $x$. Moreover,
\[
 d_*(a,b_t)\ge\max(d_x,d_{y_t})-d_x/8-d_{y_t}/4\ge d_{y_t}/2 .
\]
If $G_j$ has $j_0\le j$ atoms, only $j_0-(j-i)\le i$ remain after the
$b_t$ are counted. Their squared distances have product at least
$(d_x/8)^{2i}$, since $d_x\le1$. Use $i$ as an upper bound on the number
of atoms of $G_i$ in \eqref{eq:product} at $a$. This gives
\begin{equation}
 C \eps_i\ \ge\ w_x d_x^{2(i-1)+2i}
       \prod_{t=1}^{j-i}d_{y_t}^{\,2}
 = w_x d_x^{r_i}\prod_{t=1}^{j-i}d_{y_t}^{\,2}. \label{eq:critical}
\end{equation}
Constants absorb the bounded number of factors and the mass comparison.

To bound the product, start with $\ell=i$. Having used $\ell-i$ factors,
take $t=\ell-i+1$ and $h=h_t\ge\ell+1$. The label $h$ maximizes the
score at $y_t$. Comparing it with $\ell$ and using $r_h-r_\ell=4(h-\ell)$
gives
\[
 \prod_{v=t}^{h-i} d_{y_v}^{\,2}
 \ \ge\ d_{y_t}^{2(h-\ell)}
 \ \ge\ \sqrt{A_h/A_\ell}=\eps_h/\eps_\ell .
\]
The first inequality uses the ordering of the distances. The block ends
at $h-i\le j-i$. Replacing $\ell$ by $h$ starts the next block at $h-i+1$.
These consecutive blocks exhaust the product when $\ell$ reaches $j$,
so the lower bounds telescope to $\eps_j/\eps_i\ge\tau/\eps_i$. In
\eqref{eq:critical} this
implies $w_x d_x^{r_i}\le C \eps_i^2/\tau=C A_i$, contradicting the assumption
for large $M$. This proves $|S_j|\le j$, and finally contradicts
$|S_K|>K$.
\end{proof}

\begin{proof}[Proof of Theorem~\ref{th:adapt}]
Starting with \eqref{eq:prelim}, move all mass at a minimizing point of
\eqref{eq:delete} to a nearest other point. The $r_i$-th power cost of this
step is at most $C_1 A_i$ simultaneously for every $i$. By the triangle
inequality and $(x+y)^{r_i}\le2^{r_i-1}(x^{r_i}+y^{r_i})$, the new law
satisfies the hypotheses of Lemma~\ref{lem:delete} with a changed fixed
constant. Each step removes one support point. By the quantile partition
there are at most $1+K(K-1)/2$ initial points. Repeat until at most $K$
remain, breaking ties in lexicographic order. Thus
\eqref{eq:prelim} still holds up to a constant for the final law, with
$\rho$ restored.

If $G\in\G_j$, then $\eps_j\le\tau+Z+1/n$, so $\E A_j=O(\tau)$ by the
second moment bound of Section~\ref{sec:est}. Equation~\eqref{eq:star} also
gives $\E W_{r_j}(G_j,G;\rho)^{r_j}\le C\tau$. The triangle inequality now
gives the same bound for $\widehat G_{\rm ad}$ against $G$. The ground-distance
comparison and power conversion of Section~\ref{sec:est} complete the proof.
\end{proof}

\section{Growing Wasserstein orders and the endpoint}\label{sec:large}
Write $D_M=2L\sqrt d$, $D_C=(u-l)\sqrt d$, $D_J=D_M+D_C$, and let
$o=(0,(u+l)I/2)$. For each target $o$ projects to a center of radius
$D_T/2$. The two corners $(-L\mathbf1,lI)$ and $(L\mathbf1,uI)$ realize all
three diameters simultaneously. The covariance assertion follows by bounding
every eigenvalue of a covariance difference in $[-(u-l),u-l]$.

\Needspace{5\baselineskip}
\begin{theorem}[Large orders]\label{th:large}
Suppose $k\ge2$. Fix a target, and put $D=D_T$, $q=q_T(k)$, $\tau=n^{-1/2}$.
Constants below are independent of $p,n$.
\begin{enumerate}[label=\textup{(\roman*)}]
 \item For all finite $p\ge1$,
 $c\tau^{1/\max(p,q)}\le R_{T,p}\le S_{T,p}^{1/p}\le C\tau^{1/\max(p,q)}$.
 The fit of Section~\ref{sec:est} attains the upper order.
 \item With arbitrary probability-law estimates, for all finite $p\ge q$,
 \begin{equation}
 c (D/2)^p\tau\ \le\ S_{T,p}\ \le\ C (D/2)^p\tau. \label{eq:power}
 \end{equation}
 For every sequence $p_n\to\infty$,
 \begin{equation}
 R_{T,p_n}\sim S_{T,p_n}^{1/p_n}\sim(D/2)\,n^{-1/(2p_n)} . \label{eq:limit}
 \end{equation}
 Here $\sim$ means ratio tending to one. The upper construction for
 \eqref{eq:power} uses $p$ and need not have finite support.
 \item For $W_\infty$, the infimum over couplings of the essential supremum
 of the ground distance, the exact minimax expected distance is $D/2$ for
 every $n$. The same holds with exactly $k$ true atoms.
\end{enumerate}
\end{theorem}

\begin{proof}
For (i), take roots after the power comparison in \eqref{eq:convert}.
When $p\le q$ use the $q$-th moment bound. For $p>q$ the upper constant is
bounded by $D^{1-q/p}C_0^{1/p}$. Jensen gives the middle inequality after
taking the infima. For the colliding mixtures, the smallest distance between atoms on opposite
sides gives a lower bound independent of $p$. For the weight perturbation, $c_0^{1/p}\ge\min(1,c_0)$.
Thus \eqref{eq:test} at $a=1$ gives the uniform lower bound.

\stage{Lower bounds from overlapping sample distributions}
Use the two corners with equal weights versus weights shifted by $\pm\eta$,
$0<\eta\le1/4$. Product total variation is at most $2\sqrt n\,\eta$ by the
label calculation. The two target laws are exactly $D\eta^{1/p}$
apart. At each sample the two Wasserstein errors $L_0,L_1$ satisfy
$(L_0+L_1)/2\ge D\eta^{1/p}/2$ by the triangle inequality. Convexity gives
$(L_0^p+L_1^p)/2\ge (D/2)^p\eta$. Integrating against the pointwise minimum
of the two sample densities, of mass at least $1-2\sqrt n\,\eta$, yields
\[
 R_{T,p}\ge (1-2\sqrt n\,\eta)(D/2)\eta^{1/p},\qquad
 S_{T,p}\ge (1-2\sqrt n\,\eta)(D/2)^p\eta .
\]
Use $\eta=\tau/4$ in the second bound and $\eta=\tau/(4p)$ in the first.

\stage{An upper bound uniform in the power}
Take the fit from Section~\ref{sec:est}, with atoms $x_i$ and masses $g_i$.
Represent each row of mass by Lebesgue measure on $0<z<g_i$.
Replace the row by its image under
\begin{equation}
 y_i(z)=(1-\lambda(z))x_i+\lambda(z)o,\qquad
 \lambda(z)=\left(1-\frac4p\log_+(z/\tau)\right)_+ ,
 \quad \log_+ a=\max(0,\log a). \label{eq:move}
\end{equation}
The box is convex. Summing these images gives a measurable probability law.
Use the joint coupling from \eqref{eq:star} and \eqref{eq:Z}, so
$\int d_T^q\dd\pi\le C_0 Z'$. Index rows by joint atoms even when their
projections coincide. For each target, split a row into intervals of
lengths specified by the coupling, in decreasing order of the original
distance $d=d_T(x_i,x')$ to each destination. This order is used only in
the proof. The estimator in \eqref{eq:move} uses neither the target nor
the destinations. After replacing $x_i$ by $y_i(z)$ the normalized new
distance satisfies
\[
 \frac{\widetilde d}{D/2}\le\lambda+(1-\lambda)\frac{2d}{D}.
\]
All pieces with $d>D/4$ are at the beginning of a row. Their length in any row
is at most $L_0=C_0(4/D)^q Z'$. On these pieces the last bound is at most
$1+(4/p)\log_+(z/\tau)$. Its $p$-th power integrates to at most
\[
 \int_0^{L_0}\max(1,z/\tau)^4\dd z\le L_0+L_0^5/(5\tau^4).
\]
This has expectation $O(\tau)$ by the fifth moment estimate for $Z'$.
For $d\le D/4$ and $\lambda>0$ the normalized distance is at most
$1-(2/p)\log_+(z/\tau)$. Its $p$-th power integrates to at most
$\int_0^\infty\min(1,(\tau/z)^2)\dd z=2\tau$.
On the remainder, $d\le D/4$ and $\lambda=0$, so the normalized power is
at most $(2d/D)^q$, whose integral is controlled by the original coupling. Summing over at most
$k$ rows proves \eqref{eq:power}. If $p<q$ for another target, the changed
mass per row is at most $e^{(4k-2)/4}\tau$, preserving the $q$-cost order.
Taking $p$-th roots in \eqref{eq:power} and using the lower bound on $R_{T,p}$ proves
\eqref{eq:limit}.

\stage{Infinite order}
On a compact metric space with distance $d_0$,
$W_\infty=\sup_{m\ge1}W_m$, with $m$ restricted to integers.
Indeed, fix the marginals and put $b=\sup_m W_m\le W_\infty$.
Take a weakly convergent subsequence of $W_m$-optimal plans as $m\to\infty$.
The limit $\pi$ has the prescribed marginals. For each fixed positive
integer $j$, continuity of the bounded cost $d_0^j$ and monotonicity of
$L^p$ norms on probability spaces give $\int d_0^j\dd\pi\le b^j$. Letting $j\to\infty$
gives $\|d_0\|_{L^\infty(\pi)}\le b$. This proves the identity.
The finite-order triangle inequalities pass to the supremum. The latter
is lower semicontinuous, hence Borel, since the finite-order distances
are continuous under weak convergence on a compact space.

Fix $n$. The minimax expected $W_\infty$ loss dominates $R_{T,m}$ for
every integer $m$. In the first lower bound from the two corners, take
$\eta=\tau/(4m)$ and let $m\to\infty$. The resulting bound is $D/2$.
By Theorem~\ref{th:rates} the finite-order minimax values are unchanged
on the class of exactly $k$ atoms, even with both coordinates separately
distinct, so this lower bound holds there as well. The point mass at
the center attains the upper bound in every case. This proves (iii).
For a single atom the minimax $W_\infty$ distance has order $n^{-1/2}$
by the point estimator and the one-atom lower bound.
\end{proof}

In particular, for $k\ge2$ the two root scales $R_{T,p_n}$ and
$S_{T,p_n}^{1/p_n}$ tend to zero exactly when $p_n=o(\log n)$. If
$p_n/\log n\to\gamma\in(0,\infty)$ their limit is $(D_T/2)e^{-1/(2\gamma)}$.
If the ratio diverges their limit is $D_T/2$.

\Needspace{5\baselineskip}
\begin{proposition}[Cost of using a fixed rule]\label{pr:constant}
Suppose the same estimator sequence has worst-case expected $W_q^q$
bounded by $C\tau$ for $q=q_T(k)$ and $k\ge2$. For every $p_n\to\infty$,
\[
 \frac{\Bigl[\sup_{G\in\G_k}\E W_{p_n}(\widehat T,T(G))^{p_n}\Bigr]^{1/p_n}}
      {\tau^{1/p_n}}\longrightarrow D_T .
\]
\end{proposition}
\begin{proof}
The upper bound follows from $W_p^p\le D_T^{p-q}W_q^q$ for $p\ge q$.
Fix $0<\eps<D_T/2$. Under the equal-weight corner law, with probability at
least $1/2$ we have $W_q^q\le C_1\tau$. On this event the estimated mass in
the first corner's closed $\eps$-ball is at least $1/2-C_1\tau/\eps^q$.
Change the truth by transferring $b\tau$ from this corner to the other,
where $b=1+C_1/\eps^q$ is fixed. Eventually both new weights exceed $1/4$.
The reverse likelihood ratio of the baseline to the changed sample law has
second moment at most $(1+8b^2\tau^2)^n\le e^{8b^2}$ by labeling as before.
Cauchy--Schwarz gives the event probability at least $c_\eps>0$ under the
changed law. On this event at least $\tau$ mass must travel from the ball
to the opposite corner. The expected power is at least
$c_\eps\tau(D_T-\eps)^p$. Take roots and let $\eps\downarrow0$.
\end{proof}

\section{Discussion}\label{sec:discussion}

Theorem~\ref{th:rates} allows a single moment estimator to attain the
optimal rate for every fixed finite order. Proposition~\ref{pr:constant}
shows what this statement loses when $p$ increases. An estimator that
retains the optimal critical power risk pays a factor of two in the
limiting constant for the root of the power risk, relative to an estimator
chosen for the growing order. The distinction concerns the choice of the
estimator even when the number of components is known.

Two questions remain. The projection in \eqref{eq:direction} preserves
every relevant difference up to a constant that depends on the dimension
and the number of components. Determining the optimal dependence on
dimension would require quantitative control of this step and of the
moment fit. Also, our rates hold for approximate moment matching. They
leave open the corresponding uniform performance of maximum likelihood
on the same compact class, particularly near mixtures with vanishing
weights.

\medskip
\noindent\textbf{Use of artificial intelligence.}
Generative AI tools assisted in developing proof arguments, checking the
mathematics, performing computational tests and preparing the manuscript.

\appendix
\section{A second proof by heat interpolation}\label{sec:dualproof}
We give a dual proof of \eqref{eq:U}. We first derive the rank lemma
by counting the real roots of a polynomial along the heat flow, following
\cite[Lemma 2.2]{KB}. We then prove that the coefficients of the interpolants
needed for transport remain bounded as nodes coalesce.
For a polynomial $P$ write
\[
 \Hcal P(x,t)=\sum_{a\ge0}\frac{t^a}{2^a a!}P^{(2a)}(x).
\]
The sum is finite. Writing $\Hcal_tP=\Hcal P(\cdot,t)$, we have
$\Hcal_s\Hcal_t=\Hcal_{s+t}$ by the binomial formula and
$\Hcal_t(x^j)=H_j(x,t)$.

\stage{Counting real roots with multiplicities}
Let $P$ have degree $D$ and be nonzero. At distinct space-time points
$(x_i,t_i)$ suppose the spatial multiplicities of zeros of $\Hcal P$ are at
least $b_i$. With $t_*=\max t_i$,
\begin{equation}
 \sum_{t_i<t_*}2\lfloor b_i/2\rfloor+\sum_{t_i=t_*}b_i\le D . \label{eq:budget}
\end{equation}
Indeed, the leading coefficient in space is constant. For $t=-R^2$, $x=Ry$,
divide by the leading coefficient times $R^D$ and let $R\to\infty$.
The limit $H_D(y,-1)$ has simple real roots by Section~\ref{sec:fibre}.
For $D\ge2$ the discriminant is therefore a nonzero polynomial in time,
so only finitely many root events occur. The cases $D\le1$ are immediate.
At a real root of spatial multiplicity $h$ at $(x_0,t_0)$, rescale by
$x=x_0+\delta y$, $t=t_0\pm\delta^2$. By the time-addition law, division
by $\delta^h$ gives a nonzero constant times $H_h(y,\pm1)$ in the limit.
The minus sign gives $h$ simple real roots. For the plus sign,
$H_h(y,1)=\mathrm i^{-h}H_h(\mathrm i y,-1)$ has simple roots, of which
only the origin for odd $h$ is real. Each simple scaled root persists,
and complex roots of the original polynomial vary continuously as a multiset,
so these exhaust the $h$ roots near $x_0$. Roots that are nonreal at $t_0$ remain nonreal in a neighborhood of $t_0$. Thus $2\lfloor h/2\rfloor$ real roots are lost on passing
the event. At the final time all $h$ incoming roots count, with multiplicity.
Summing over events proves \eqref{eq:budget}.

Choose one point at maximal time as exceptional. Prescribe the spatial
derivatives of orders zero through $2m_i-2$ there and through $2m_i-1$ at
each other point. These are $2m-1$ conditions for $m=\sum m_i$.
By \eqref{eq:budget} the homogeneous system on polynomials of degree at most
$2m-2$ has only the zero solution. The interpolation map is bijective.
Dropping the additional derivative rows leaves independent functionals.
Their values on $x^h$ are $h![z^h]z^j E_{x_i,t_i}(z)$ for derivative order
$j$. This proves Lemma~\ref{lem:rank} again.

\stage{Uniform interpolation}
Take $m\ge2$ distinct nodes $u_i=(x_i,t_i)$ in a bounded box and $r=2m-2$.
Choose one latest-time node as exceptional. Interpolate
$Q=\Hcal P$ with $\deg P\le r$ by the values $f_i$ and by $Q_x=0$ at all
nonexceptional nodes. If one $f_i$ is zero and
$|f_i-f_j|\le\rho_1(u_i,u_j)^r$, then the coefficients of $P$ are uniformly
bounded. The point is to keep this bound when nodes coalesce.

We first show how coalescing interpolation nodes force a multiple root.
Consider a sequence of node configurations along which every node converges
and the exceptional index is fixed. Let the initial polynomials $P_n$ of
bounded degree $J\ge r$ converge in coefficients to a nonzero polynomial.
Suppose the values of $Q_n=\Hcal P_n$ at the nodes tend to zero, their
pairwise differences are at most $\eta_n\rho_1^r$ with $\eta_n\to0$,
and all required first derivatives vanish. At the common limit of any
cluster of $h$ coalescing nodes the limiting heat polynomial has spatial
multiplicity at least
\[
 b=2h-\ind_{\{\text{the cluster contains the exceptional index}\}} .
\]
The assertion uses only the hypotheses inside that cluster and the
latest-time property if the exception is present.

Induct on $h$. The singleton case is continuity. If the first nonzero spatial
derivative at the limit has order $a<b$, we have $1\le a\le r$, since a
cluster without the exception has at most $m-1$ nodes. Pick an actual node
$(x_n,t_n)$ in the cluster and let $\delta_n$ be its cluster diameter.
Write $c_{v,n}=\partial_x^v Q_n(x_n,t_n)/v!$ and
$D_n=\max_{1\le v\le J}|c_{v,n}|\delta_n^v\ge c\delta_n^a$. Then
\[
 \frac{Q_n(x_n+\delta_n y,t_n+\delta_n^2 s)-Q_n(x_n,t_n)}{D_n}
  =\sum_{v=1}^J \frac{c_{v,n}\delta_n^v}{D_n}H_v(y,s).
\]
Pass to a subsequence. The coefficients on the right have maximum modulus one
and those above $a$ vanish in the limit. The new limit is nonzero of degree
at most $a$. In the new coordinates the difference bound has multiplier
$\eta_n\delta_n^r/D_n\to0$. The anchor value is zero, and derivative
conditions are unchanged. Normalization to diameter one forces at least two limit clusters
after passing to a subsequence. Apply the induction hypothesis to each
and use \eqref{eq:budget}. Earlier clusters require even multiplicities
because the exceptional point, if present, is still latest. Thus the degree
is at least $b$, a contradiction.

If the interpolation coefficients were unbounded, divide by their diverging
maximum norm and take a limit. Anchoring bounds the original values, so
the preceding multiplicity bound applies. At all limit centers \eqref{eq:budget}
requires degree at least $2m-1$. This contradicts the bound $r$.

\stage{Higher coefficients}
For $r<j\le J$ interpolate the values of $\Hcal g$ and the nonexceptional
first derivatives of $\Hcal g$, $g(x)=x^j$, by $\Hcal P$ with $\deg P\le r$.
If $\norm{P}$ in coefficient norm diverged, use $(P-g)/\norm{P}$ in the
multiplicity bound above. Node values and the prescribed derivatives vanish
exactly, and the nonzero limit has degree at most $r$. This is the same
contradiction. Integrating the bounded interpolant against $\xi$ and using
$\int H_h\dd\xi=h!e_h$ gives $N_J\le C N_r$.

\stage{Duality}
For balanced masses use the shortest-path metric $d'$ on the complete
node graph with edge lengths $\rho_1^r$. Simple paths and power means give
$(m-1)^{1-r}\rho_1^r\le d'\le\rho_1^r$.
By finite linear programming duality, transport for $d'$ equals the supremum
of signed integrals of 1-Lipschitz functions for $d'$. Indeed, for dual
variables $a_x+b_y\le d'(x,y)$ use
$f(z)=\min_y(d'(z,y)-b_y)$, which dominates $a$ at positive nodes and is
at most $-b$ at negative nodes. Balance permits anchoring. Uniform interpolation
of each such $f$ bounds the dual value by $C N_r$. Thus an optimal plan for
$d'$ has $\rho_1^r$ cost at most $C N_r$ by comparison.
For unequal masses remove exactly $|e_0|$ from the larger side. The low-order
norm increases by at most $C|e_0|$. The balanced plan is then feasible for
the partial problem. If support sizes decrease, raise the power using the
box diameter. Empty and singleton cases are immediate. This proves both
parts of \eqref{eq:U}.

\section{Growing powers for a single Gaussian}\label{sec:singleton}
Here $k=1$. Any estimated distribution can be replaced by a point mass at its barycenter. The compact target box is convex and the distance is induced by
a norm, so Jensen's inequality improves or preserves every $W_p$ loss against
a point mass. In particular $R_{T,p}=R_{T,1}$ exactly. The powered risks have
a different transition.

\Needspace{5\baselineskip}
\begin{proposition}\label{pr:one}
Put $\sigma_M^2(v)=v$, $\sigma_C^2(v)=2v^2$ and $\sigma_J^2(v)=v+2v^2$.
For $p=p_n\to\infty$ with $p=o(n)$,
\[
 S_{T,p}^{1/p}\sim \sigma_T(u)\sqrt{p/(en)} .
\]
For $p/n\to\gamma\in(0,\infty)$ the limit of $S_{T,p}^{1/p}$ is
\begin{equation}
 F_T(\gamma)=\sup_{z=(m,V),\, V\succ0}
 \min_{b\in\Theta_T}\max_{\theta\in\Theta}d_T(b,\theta_T)e^{-I(z;\theta)/\gamma},
 \label{eq:variational}
\end{equation}
where $m\in\R^d$, $\theta=(\mu,\Sigma)$, $\Theta_T$ and $\theta_T$ are the
projected box and parameter, and
\[
 I(z;\theta)=\tfrac12\big\{\tr(\Sigma^{-1}V)+(m-\mu)^\top\Sigma^{-1}(m-\mu)
 -d+\log(\det\Sigma/\det V)\big\}.
\]
For $p/n\to\infty$ the limit is $D_T/2$.
\end{proposition}
\begin{proof}
\startstep{Sublinear growth}
Project the sample mean and the sample covariance with denominator $n$ onto
their respective boxes. Put $Y=X-\mu$, $U=(Y,YY^\top-\Sigma)$ and use
the norm $\norm{\cdot}_T$ of the selected coordinates. A dual unit-ball
functional of $U$ is $a^\top Y+\langle B,YY^\top-\Sigma\rangle_F$ with
$\norm{a}_2,\norm{B}_F\le1$, $B$ symmetric and unused coefficients set to zero.
Its variance is
$a^\top\Sigma a+2\tr(B\Sigma B\Sigma)\le\sigma_T^2(u)$,
by symmetry and diagonalizing $\Sigma^{1/2}B\Sigma^{1/2}$.
Absolute values are uniformly bounded by an affine function of the squared
norm of a standard Gaussian. The log moment generating functions thus have
uniformly bounded third derivatives near zero, and are at most
$(1+\eps)\sigma_T^2(u)t^2/2$ for sufficiently small $|t|$. A finite net of
the dual unit ball represents the norm from below within factor $1-\eps$.
Chernoff's bound, optimized at small $t$, gives for small $x>0$
\[
 \Prob(\norm{\bar U}_T>x)\le C_\eps
 \exp\left(-\frac{nx^2(1-\eps)^2}{2(1+\eps)\sigma_T^2(u)}\right).
\]
If the covariance is used the extra error is at most $\norm{\bar Y}_2^2$ by
nonexpansiveness. The probability this exceeds $\eps x$ is at most
$C e^{-c n\eps x}$ by Gaussian tails. Reduce the range of $x$ and replace
$x$ by $(1-\eps)x$ in the main bound. The actual error $W$ then satisfies
$\Prob(W>x)\le C_\eps e^{-n b_\eps x^2}$ up to a fixed $x_\eps>0$ with
$b_\eps\to 1/(2\sigma_T^2(u))$ as $\eps\downarrow0$. Use the fixed threshold
tail and $W\le D_T$ above it. Integration yields
\[
 \E W^p\le C_\eps (nb_\eps)^{-p/2}\Gamma(1+p/2)
             + C_\eps D_T^p e^{-c_\eps n}.
\]
Take $p$-th roots, use Stirling's formula and let $\eps\downarrow0$. The root
of the second term is $o(\sqrt{p/n})$.

For the reverse inequality take $\theta_0=(0,vI)$, $l<v<u$.
Let $a=v e_1/\sigma_T(v)$ and $B=2v^2 e_1e_1^\top/\sigma_T(v)$,
zeroing the unused coordinate. Then
$\norm{a}_2^2/v+\norm{B}_F^2/(2v^2)=1$ and $\norm{(a,B)}_T=\sigma_T(v)$.
Put $h=\sqrt{p/n}$ and $\theta_\pm=\theta_0\pm h(a,B)$, eventually in the
box. Under the baseline, $\log(f_0/f_\pm)$ for one sample has mean
$h^2/2+O(h^3)$ and variance $O(h^2)$. The mean follows by expanding the
inverse and log determinant in $I(\theta_0;\theta_\pm)$, the Gaussian
relative entropy obtained by direct integration. The centered part is a
linear and quadratic expression with coefficients $O(h)$. For $n$ samples
the mean is $p/2+o(p)$ and variance $O(p)$. Chebyshev with deviations $p^{3/4}$
gives a common event of baseline probability tending to one on which both
densities dominate the baseline by a factor at least $\exp(-p/2-o(p))$.
Use the common-part argument with target separation $2h\sigma_T(v)$ and
then let $v\uparrow u$.

\stage{Linear growth}
For each fixed $z$ in \eqref{eq:variational} and any finite list $\theta_i$,
the law of large numbers gives a common event of $N_d(z)^n$ probability
tending to one on which
$f_{\theta_i}^n/f_z^n\ge e^{-n(I(z;\theta_i)+\eps)}$ for every $i$.
Here $N_d(z)$ denotes the Gaussian at $z$, even if $z$ is outside the box.
Denote this event by $E_n$ and the size of the list by $m_0$.
Average the risks over the list, restrict the integral to $E_n$, and
bound the sum of the weighted powers below by their maximum. This gives
\[
 S_{T,p}^{1/p}\ge
 \left(\frac{N_d(z)^n(E_n)}{m_0}\right)^{1/p}
 \min_{b\in\Theta_T}\max_{1\le i\le m_0}
 d_T(b,(\theta_i)_T)e^{-n(I(z;\theta_i)+\eps)/p}.
\]
First let $n\to\infty$ with the list fixed. Then take increasingly fine
finite nets of $\Theta$, use uniform continuity for fixed $z$, let
$\eps\downarrow0$ and take the supremum over $z$.

For the upper bound write $\widehat z=(\bar X,\widehat V)$, where
$\widehat V=n^{-1}\sum_i(X_i-\bar X)(X_i-\bar X)^\top$. Fix $A>0$.
Since the observations come from a single Gaussian with $\Sigma\preceq uI$
and bounded mean, $C_\lambda=\sup_\theta\E_\theta e^{\lambda\norm{X}_2^2}$
is finite for $0<\lambda<1/(2u)$. Choose $M$ with
$\lambda M-\log C_\lambda>2A$. With probability at least $1-e^{-2An}$,
\[
 n^{-1}\sum_i\norm{X_i}_2^2\le M,\qquad
 \norm{\bar X}_2\le\sqrt M,\qquad 0\preceq\widehat V\preceq MI .
\]
The exponential Markov inequality gives the first bound, which implies the others.
On this event $v\mapsto v^\top\widehat Vv$ is $2M$-Lipschitz on the unit
sphere. If $\lambda_{\min}(\widehat V)<\delta$, some point of a fixed
$\delta/(2M)$-net has sample variance at most $2\delta$.

For a fixed unit vector $v$, projecting $(v^\top X_i)_{i=1}^n$ onto the orthogonal complement of the constant vector in $\R^n$ gives $nv^\top\widehat Vv/(v^\top\Sigma v)\sim\chi^2_{n-1}$. Thus
for $t>0$,
\[
 \Prob_\theta\{v^\top\widehat Vv\le2\delta\}
 \le e^{2t\delta n/l}(1+2t)^{-(n-1)/2}.
\]
Choose $t$ with $\tfrac12\log(1+2t)>4A$, then $0<\delta<M$ with
$2t\delta/l<A$. The last bound is $O(e^{-3An})$. The net is finite and
independent of $n$, so a union bound gives
\[
 K_A=\{(m,V):\norm{m}_2\le\sqrt M,\ \delta I\preceq V\preceq MI\},
 \qquad \sup_\theta\Prob_\theta(\widehat z\notin K_A)\le e^{-An}
\]
for all sufficiently large $n$.

Partition $K_A$ into finitely many sufficiently small Borel cells with
representatives $z_j$. In each cell take the minimizing action at $z_j$
in \eqref{eq:variational}. When $\widehat z=s$ is in that cell, the sample
quadratic form gives the identity and bound
\[
 \log(f_\theta^n/f_{z_j}^n)
 =-n\{I(s;\theta)-I(s;z_j)\}\le -n\{I(z_j;\theta)-\eps\}.
\]
The inequality is uniform by compactness. Write $J_0$ for the number of
cells, $b_j$ for their actions and $\widehat b$ for the resulting rule,
with any fixed action outside $K_A$. Integrating on each cell against
$N_d(z_j)^n$ and bounding its probability by one gives
\[
 \sup_\theta\E_\theta d_T(\widehat b,\theta_T)^p
 \le J_0e^{n\eps}
 \left(\max_{j,\theta} d_T(b_j,\theta_T)e^{-nI(z_j;\theta)/p}\right)^p
 +D_T^p e^{-An}.
\]
For fixed $A,\eps$, $J_0^{1/p}\to1$ and the exponentials in the maximum
converge uniformly by compactness. Taking $p$-th roots gives an upper
limit at most the larger of $e^{\eps/\gamma}F_T(\gamma)$ and
$D_Te^{-A/\gamma}$.
Let $\eps\downarrow0$ and $A\to\infty$.

\stage{Superlinear growth}
For single atoms at the two corners let the one-sample density overlap be
$\alpha>0$. The product overlap is at least $\alpha^n$. Hence the power
risk root is at least $(D_T/2)\alpha^{n/p}$ and the center attains the
limiting bound.
\end{proof}
Fixing $z$ and two distinct target points shows that the variational expression is positive. Together with the fixed-power bounds and monotonicity on
bounded sets of powers, the result shows that one-atom consistency in
$S_{T,p}^{1/p}$ holds exactly for $p=o(n)$.

\end{document}